\documentclass[12pt]{article}

\usepackage{amsmath,amssymb,amsfonts,theorem,makeidx,latexsym,epsfig,subfigure}
\usepackage{color}

\newtheorem{defn}{Definition}[section]

\newtheorem{lemma}[defn]{Lemma}

{\theorembodyfont{\rmfamily}

\newtheorem{ex}[defn]{Example}}

\newtheorem{thm}[defn]{Theorem}

\newtheorem{prop}[defn]{Proposition}

\newtheorem{cor}[defn]{Corollary}

\numberwithin{equation}{section}

\newcommand{\h}{{\cal H}}

\newcommand{\lk}{\lambda_k}

\newcommand{\ltr}{ L^2(\mathbb R) }

\newcommand{\ltn}{{\ell}^2(\mathbb N)}

\newcommand{\mn}{\mathbb N}

\newcommand{\mr}{\mathbb R}

\newcommand{\mz}{\mathbb Z}

\newcommand{\mts}{ \{E_{mb}T_{na}g \}_{m,n \in \mz}}

\def\bp{{\noindent\bf Proof. \ }}

\def\ep{\hfill$\square$\par\bigskip}

\def\bqs{\begin{equation}}

\def\eqs{\tag*{$\square$}\end{equation}\par\bigskip}

\def\la{\langle}

\def\ra{\rangle}

\def\ga{\gamma}

\def\ftk{\{f_k\}_{k=1}^\infty}

\def\etk{\{e_k\}_{k=1}^\infty}

\def\suk{\sum_{k=1}^\infty}

\def\nl{\left|\left|}

\def\nr{\right|\right|}

\def\span{\overline{\text{span}}}

\def\Span{\text{span}}

\def\supp{\text{supp}}

\def\vn{\vspace{.1in}\noindent}

\def\bop{\begin{op}\rm}

\def\eop{\end{op}}

\def\bee{\begin{eqnarray}}

\def\ene{\end{eqnarray}}

\def\bes{\begin{eqnarray*}}

\def\ens{\end{eqnarray*}}

\def\bei{\begin{itemize}}

\def\eni{\end{itemize}}

\def\bt{\begin{thm}}

\def\et{\end{thm}}

\def\bc{\begin{cor}}

\def\ec{\end{cor}}

\def\bpr{\begin{prop}}

\def\epr{\end{prop}}

\def\bl{\begin{lemma}}

\def\el{\end{lemma}}

\def\bd{\begin{defn}}

\def\ed{\end{defn}}

\def\bex{\begin{ex}}

\def\enx{\end{ex}}

\def\bfi{\begin{fig}}

\def\efi{\end{fig}}

\def\lk{\lambda_k}

\def\mno{\mn_0}

\def\lkn{\{\lambda_k\}_{k=1}^\infty}

\title{A short proof of a conjecture/theorem about redundancy of Carleson frames}

\date{\today}

\author{Ole Christensen, Marzieh Hasannasab, Diana Stoeva}

\begin{document}

\maketitle

\begin{abstract} It  was conjectured in \cite{CHPS,CH} and proved in \cite{KB} that certain Carleson frames $\{T^{k}\varphi\}_{k=0~}^\infty $ have a very particular type of overcompleteness, namely that for any $N\in \mn,$ and any choice of
	$j_k \in \{0, 1, \dots, N-1\}, \, k\in \mno,$ the subsequence  $ \{T^{Nk+j_k} \varphi\}_{k=0}^\infty$  
	is a frame. The purpose of this note is to give a short proof based on the results in \cite{CHPS}, the M\"untz-Sz\'asz theorem and standard frame theory.

\end{abstract}

\section{Introduction}
Let $\h$ denote a separable Hilbert space.
In \cite{A1} Aldroubi et al. provided an elegant construction of a class of frames 
of the form $\{T^{k}\varphi\}_{k=0~}^\infty, $ for
certain bounded linear operators
$T: \h \to \h$ and some $\varphi \in \h.$ In \cite{CHPS} it was shown that these frames have remarkable  redundancy properties, and the name {\it Carleson frames} was coined. The paper concluded with the following conjecture:

\vspace{.09in}\noindent{\bf Conjecture:}
{\it Consider the following setup:
\bei \item[(i)]  Let $\{\lambda_j\}_{j=1}^\infty$ be a strictly increasing sequence of scalars
belonging to $]0,1[$ which satisfies the Carleson condition, i.e.,
 $\displaystyle\inf_{n\in \mn} \prod_{j\neq n}\frac{|\lambda_j-\lambda_n|}{|1-\overline{\lambda_j}\,\lambda_n|}>0.$
\item[(ii)] Let $\{e_j\}_{j=1}^\infty$ denote an orthonormal basis for $\h,$ and  consider the
bounded linear operator $T: \h \to \h$
given by $Te_j:= \lambda_j e_j, \, j\in \mn.$
\item[(iii)]
Let $\{m_j\}_{j=1}^\infty$
be any scalar sequence such that $0< C_1 \le | m_j| \le C_2 < \infty,$ and define
$\varphi \in \h$ by  
$ \varphi:= \sum_{j=1}^\infty  m_j \sqrt{1-|\lambda_j |^2} \, e_j.$
\eni 
Then, for any  $N\in \mn$ and any choice of
$j_k \in \{0, 1, \dots, N-1\}, \, k\in \mno,$ the set
\bee \label{10918ea}  \{T^{Nk+j_k} \varphi\}_{k=0}^\infty  \ene
is a frame  for $\h$.}
\newpage
\vspace{.5cm} Note that the original
result in the paper \cite{A1} corresponds to the case $N=1, j_k=0, \, k\in \mno$ (and with the sequence  $\{\lambda_j\}_{j=1}^\infty$ just belonging to the open unit disc,
without necessarily being positive and increasing).

The conjecture was  confirmed by Krishtal and Miller in \cite{KB}.
The purpose of this short note is to 
give a shorter and more transparent 
proof which avoids several of
the technical difficulties in \cite{KB}; see a more detailed description below. 
 Since
\cite{CHPS} and the stated conjecture trigged additional interest in Carleson frames and their very particular properties \cite{HF,KBM,KB-2,KP}, it is relevant to record this short-cut to the proof, as it is likely to have an impact on other results as well.

As well the proof in \cite{KB} as our proof apply a result from  \cite{CHPS}
(Lemma \ref{10918f} below) and the M\"untz-Sz\'asz Theorem (Theorem 5.6 in \cite{Heil} and stated as Lemma \ref{260409a} below).

\bl  \label{10918f} Under the assumptions
(i)--(iii), 
consider the resulting Carleson frame $ \{T^k \varphi\}_{k=0}^\infty.$  Fix  any $N\in \mn.$ Then, for any choice of
$j_k \in \{0, 1, \dots, N-1\}, \, k\in \mno,$ there exists $J\in \mn$ such that the set
\bee \label{10918e} \{T^{Nk} \varphi\}_{k=0}^{J-1} \cup \{T^{Nk+j_k} \varphi\}_{k=J}^\infty  \ene
is a frame for $\h$. \el

\bl \label{260409a} Let $\{\alpha_k\}_{k=0}^\infty$ be an increasing sequence of  positive integers.
Then, for any $0<a<b<\infty$, the monomials $\{x^{\alpha_k}\}_{k=0}^\infty$ are complete in $C[a,b]$  if and only if $\sum_{k=0}^\infty \frac{1}{a_k} = \infty$. 
\el    

 For notational convenience the proof in \cite{KB} is performed in the Hilbert space $\h= \ell^2(\mn).$ Letting $\{\delta_j\}_{j=1}^\infty$ denote the standard orthonormal basis for $\ltn,$ 
and $P_n: \ltn \to V_n:=\span  \{\delta_j\}_{j=n}^\infty$ be the orthogonal projection  on $V_n$, an application of
Lemma  
\ref{10918f} and a standard perturbation result yields that for a fixed and sufficiently large $J\in \mn,$ the sequence
$\{P_J T^{Nk+j_k}\varphi\}_{k=0}^\infty$ is a frame for $V_J.$ This implies that the
associated synthesis operator $\Phi_J$ is surjective.  A technically involved argument is then applied to show that
if the synthesis operator for
a family $\{P_n T^{Nk+j_k}\varphi\}_{k=0}^\infty$ is surjective for {\it some} $n\in \mn, n\ge 2,$
also the synthesis operator for $\{P_{n-1} T^{Nk+j_k}\varphi\}_{k=0}^\infty$ is surjective; applying this argument
a finite number of times, it is finally
concluded that  $\{P_1 T^{Nk+j_k}\varphi\}_{k=0}^\infty=
\{ T^{Nk+j_k}\varphi\}_{k=0}^\infty$ is
a frame for $V_1= \ltn.$

Our shorter proof below replaces this technical part with an application of a standard result in frame theory.

\vn{\bf Proof of the conjecture:} Fix  any $N\in \mn$ and any choice of
$j_k \in \{0, 1, \dots, N-1\}, \, k\in \mno.$ According to Lemma \ref{10918f}  there exists $J\in \mn$ such that the set
in \eqref{10918e} is a frame for $\h.$   Since the addition of a finite collection of vectors to a frame keeps the frame property, also
$\{T^{Nk} \varphi\}_{k=0}^{J-1} \cup \{T^{Nk+j_k} \varphi\}_{k=0}^\infty$  
is a frame for $\h$. A classical result in frame theory states that removal of a finite collection of vectors from a frame either leaves a frame or an incomplete set (see \cite{DS} or Theorem 5.4.7 in \cite{CB}).  Thus, to prove that $\{T^{Nk+j_k} \varphi\}_{k=0}^\infty$ is a frame  for $\h,$ it is enough to show that
$\h= \span \{T^{Nk+j_k} \varphi\}_{k=0}^\infty.$ In order to do so, we apply an idea from \cite{HF}. Let $f\in \h$ and $\epsilon >0$ be given. Then there exist  a {\it finite} sequence $\{d_k\}_{k=0}^\infty$ such that
\bee \label{eps2} 
 \nl f- \left(\sum_{k=0}^{J-1} d_k T^{Nk}\varphi +
\sum_{k=J}^\infty d_k T^{Nk+ j_k}\varphi \right)\nr \le \epsilon/2.\ene
%
Consider now the polynomial
$P(x):= \sum_{k=0}^{J-1} d_k x^{Nk} +
\sum_{k=J}^\infty d_k x^{Nk+ j_k}$ and the powers occuring in 
\eqref{10918ea}, i.e., the integers  $\alpha_k:=Nk+j_k, k\in \mno;$ they are clearly positive  for $k\ge 1,$   increasing, and $\sum_{k=1}^\infty  \frac1{\alpha_k}=\infty.$

By assumption on the sequence $\{\lambda_k\}_{k=1}^\infty\subset \mathbb{D},$ we have that $a:= \inf \lambda_k = \lambda_0 \in ]0,1[.$ 
Now, applying Lemma \ref{260409a}, the monomials $\{x^{\alpha_k}\}_{k=1}^\infty$ (and hence also $\{x^{\alpha_k}\}_{k=0}^\infty$) are complete in $C[a,1].$ 
Thus, there exist a polynomial $Q\in \Span \{x^{\alpha_k}\}_{k=0}^\infty,$ i.e.,
$ Q(x)= \sum_{k=0}^\infty c_k x^{\alpha_k}$ for a {\it finite} sequence $\{c_k\}_{k=0}^\infty,$  such that
\bes ||P-Q||_\infty := \sup_{x\in [a,1]} | P(x)-Q(x)| \le \frac{\epsilon}{2 \, || \varphi||}.\ens 
%
Using (\ref{eps2}), it follows that

\bes \nl f -  \sum_{k=0}^\infty c_k T^{\alpha_k} \varphi \nr 
& \le  &   \epsilon/2 + 
 \nl \sum_{k=0}^{J-1} d_k T^{Nk}\varphi +
\sum_{k=J}^\infty d_k T^{Nk+ j_k}\varphi - \sum_{k=0}^\infty c_k T^{\alpha_k}\varphi \nr. \ens
Applying now the expression for $\varphi $ in (iii) of the conjecture,

\bes \sum_{k=0}^\infty c_k T^{\alpha_k}\varphi
 =  \sum_{k=0}^\infty c_k T^{\alpha_k}
 \sum_{j=1}^\infty  m_j \sqrt{1-|\lambda_j |^2} \, e_j  = 
 \sum_{j=1}^\infty  m_j \sqrt{1-|\lambda_j |^2} \,  Q(\lambda_j)e_j.\ens 
 Applying the same calculation on
$\sum_{k=0}^{J-1} d_k T^{Nk}\varphi +
\sum_{k=J}^\infty d_k T^{Nk+ j_k}\varphi$ yields

\bes  \nl f -  \sum_{k=0}^\infty c_k T^{\alpha_k} \varphi \nr & \le & \epsilon/2 +  
\nl \suk m_k \sqrt{1- \lambda_k^2}\left(P(\lambda_k)- Q(\lambda_k)\right) e_k \nr \\ & = &
\epsilon/2 +  
\left(\suk |m_k|^2 (1- \lambda_k^2) \left(P(\lambda_k)- Q(\lambda_k)\right)^2\right)^{1/2} \\ & \le  &\epsilon/2 + 
||P-Q||_\infty \, ||\varphi|| \le \epsilon.
\ens This proves that $\h= \span \{T^{Nk+j_k} \varphi\}_{k=0}^\infty,$ as desired. \ep

\noindent{\bf Acknowledgements:}
D. Stoeva acknowledges support from the Austrian Science Fund
(FWF) through 
the project
“Challenges in Frame Multiplier Theory”, grant DOI 10.55776/P35846.

{\bf \noindent Ole Christensen, 
	Department of Applied Mathematics and Computer Science,
	Technical University of Denmark,
	Building 303,
	2800 Lyngby, Denmark, 
	Email: ochr@dtu.dk
	
	\vn Marzieh Hasannasab, 	Department of Applied Mathematics and Computer Science,
	Technical University of Denmark,
	Building 303,
	2800 Lyngby, Denmark,
	Email:  mhas@dtu.dk
	
	\vn Diana Stoeva, Department of Mathematics, University of Vienna, Austria,
	Email:  diana.stoeva@univie.ac.at
	
}

\newpage

	%
	%
	%
	%


\end{document}